\documentclass[11pt,letterpaper]{article}
\usepackage[T1]{fontenc}
\usepackage[utf8]{inputenc}
\usepackage{lmodern,amsmath,amsthm,amssymb,microtype}
\usepackage[letterpaper,textwidth=6.24in,textheight=8.72in,headheight=15pt,headsep=18pt,footskip=29pt,centering]{geometry}
\usepackage{fancyhdr,xcolor}
\definecolor{navy}{HTML}{183F52}
\usepackage[unicode,colorlinks=true,citecolor=navy,linkcolor=navy,urlcolor=navy]{hyperref}
\usepackage{bookmark}
\input{glyphtounicode}
\hypersetup{pdftitle={Determining a Markov intertwining from the probability of zero},pdfauthor={Matt Bolton},pdfsubject={Probability and Markov semigroups}}
\allowdisplaybreaks[1]
\newcommand{\N}{\mathbb N_0}
\newcommand{\E}{\mathsf E}
\newcommand{\dd}{\mathrm d}

\newcommand{\D}{\mathbb D}
\newcommand{\e}{\mathrm e}
\newcommand{\ind}{\mathbf 1}
\newcommand{\pz}{e_0}

\numberwithin{equation}{section}
\newtheorem{theorem}{Theorem}[section]
\newtheorem{lemma}[theorem]{Lemma}
\newtheorem{corollary}[theorem]{Corollary}
\newtheorem{proposition}[theorem]{Proposition}
\begin{document}
\thispagestyle{plain}
\begin{center}
{\Large\bfseries\color{navy} Determining a Markov intertwining\\[3pt]from the probability of zero\par}
\vspace{9pt}
{\large Matt Bolton}\par
\vspace{3pt}
{\small Tiffany Systems, Canada\enspace $\cdot$ \enspace \href{https://orcid.org/0009-0000-5994-1380}{ORCID 0009-0000-5994-1380}}\par
\vspace{2pt}{\small 30 December 2026}
\end{center}
\begin{abstract}
\noindent Can equality of two count predictions be certified by checking only their probabilities of zero? For a reversible input process and a class of count semigroups, testing every starting state at any infinite set of distinct positive times gives intertwining almost everywhere under the stationary law. With square-integrable transition densities at some positive time, the conclusion holds everywhere. Under absolute continuity alone, the sharp universal criterion for reversible count dynamics is a Blaschke divergence condition. For linear birth and death processes with immigration, it reduces to divergence of the sum of the exponential time discounts. We construct counterexamples for every failing schedule. Comparing the full count laws at one positive time also suffices under absolute continuity.
\end{abstract}

\section{What can an empty system tell us?}

Suppose a device reports a random count from the state of a process. There are two ways to predict the count after time $t$. Run the process first and then use the device, or take a reading now and evolve the count according to the proposed count process. If the predictions agree for every starting state and every time, the device defines a Markov intertwining. Suppose instead that the only recorded event is that the count is zero.

For example, consider a queue with Poisson immigration at rate $\mu>0$ and independent unit-rate departures per customer. If the initial number of customers is $n$, the probability of an empty queue at time $t$ is
\[
 \exp\{-\mu(1-\e^{-t})\}(1-\e^{-t})^n.
\]
The empty-queue probability therefore samples the generating function of a random initial count at $1-\e^{-t}$. It is tempting to apply the analytic identity theorem immediately. There are two difficulties. The other prediction also varies with time, and the sample points can converge to the boundary of the disk of convergence.

The distinction is visible on two observation schedules. For this queue, testing at all positive integer times suffices for equality almost everywhere under the stationary input law. A single exceptional starting state can still invalidate the identity. Testing instead at times $\log(k+1)$, $k\ge1$, rules out this failure under absolute continuity of the input transitions. For the diffusion in Section~\ref{lag}, even the integer schedule works at every starting point.

Classical birth and death processes with Poisson or negative binomial equilibrium are discussed in Griffiths~\cite{griffiths}. Miclo and Patie~\cite{gateway} exhibit intertwinings between continuous and discrete Laguerre semigroups. Lin and Dou~\cite{lin} study when a distribution is determined by countably many Laplace--Stieltjes values.

\newpage
\subsection{Setup}
Let $P=(P_t)_{t\ge0}$ be a Markov transition semigroup on a measurable space $\E$ with invariant probability $\pi$. Assume that $P$ acts as a strongly continuous self-adjoint contraction semigroup on $L^2(\pi)$. Let $Q=(Q_t)_{t\ge0}$ be a Markov semigroup on $\N=\{0,1,\ldots\}$ with invariant law $p$, where $p_n>0$ and
\begin{equation}\label{exp}
 G(z)=\sum_{n\ge0}p_nz^n,\qquad G(R)<\infty\quad\text{for some }R>1.
\end{equation}
Write $\pz=\ind_{\{0\}}$. Our assumption on the count dynamics concerns a single column. For $q=\e^{-t}$ and $t>0$, suppose
\begin{equation}\label{col}
 (Q_t\pz)(n)=c(q)\,u(q)^n ,
\end{equation}
where $u$ is real analytic on a neighborhood of $[0,1]$, strictly decreasing on $[0,1]$, with $u(0)=1$ and $u(1)=0$. Invariance gives $c(q)=p_0/G(u(q))$, positive and real analytic near $[0,1]$. No reversibility assumption on $Q$ is needed for the positive results.

For a measurable Markov kernel $K$ from $\E$ to $\N$, write $K_n(x)=K(x,n)$ and $F_x(z)=\sum_n K_n(x)z^n$. The zero-count test at $t$ is
\begin{equation}\label{zero}
 P_tK_0(x)=c(\e^{-t}) F_x\big(u(\e^{-t})\big).
\end{equation}
A \emph{link} satisfies $P_tK=KQ_t$ at every input for every $t>0$. All tests compare exact probabilities as functions of the input.

\subsection{The determination criteria}
For pointwise results we use the following assumptions in stages.
\begin{align}
 &P_t(x,\cdot)\ll\pi &&(t>0,\ x\in\E), \tag{A}\label{A}\\
 &\text{for each }x\text{ there exists }s>0\text{ such that }
       \frac{\dd P_s(x,\cdot)}{\dd\pi}\in L^2(\pi). \tag{B}\label{B}
\end{align}
For $T\subset(0,\infty)$ set $\mathcal B(T)=\sum_{t\in T}[1-u(\e^{-t})]$, taking the supremum over finite subsums.

\begin{theorem}\label{main}
In the setup of Section~1.1 the following conclusions hold.
\begin{enumerate}\setlength{\itemsep}{2pt}\setlength{\parsep}{0pt}
\item If $T$ is infinite and \eqref{zero} holds $\pi$-almost everywhere for each $t\in T$, then $\pi K=p$ and $P_tK=KQ_t$ almost everywhere for each $t>0$. Null sets may vary with time.
\item Under \eqref{A}, $K$ in part 1 agrees almost everywhere with a unique link. If the tests hold everywhere and $\mathcal B(T)=\infty$, $K$ itself is a link.
\item Under \eqref{A} and \eqref{B}, pointwise tests on any infinite $T$ imply that $K$ is a link.
\item Under \eqref{A}, $P_sK=KQ_s$ everywhere at one $s>0$ implies $K$ is a link.
\end{enumerate}
\end{theorem}

The criteria are sharp in two senses. Every finite set is exactly the set of successful zero-count tests for some kernel with the prescribed output marginal, even with a two-state reversible input. If $Q$ itself is reversible and strongly continuous on $L^2(p)$, then $\mathcal B(T)=\infty$ is necessary for a guarantee over \emph{all} inputs satisfying \eqref{A}. A single state of zero stationary mass supplies a counterexample for each $T$ with $\mathcal B(T)<\infty$.

The spectral argument below treats the time dependence on the left of \eqref{zero} and separates the stationary problem from the choice of rows on null sets. Once the stationary problem is settled, classical uniqueness for bounded analytic functions gives the threshold for those rows.

\section{Recovery under the stationary law}\label{regular}

The first step obtains an exponential tail after averaging over inputs. No moment bound on any individual row of $K$ is assumed.

\begin{lemma}\label{positive}
Let $M(z)=\sum_{n\ge0} m_nz^n$ with $m_n\ge0$ and $\sum m_n<\infty$. Suppose $H$ is real analytic near $[0,1]$. If $M$ and $H$ agree at infinitely many distinct points in $(0,1)$, they agree throughout $[0,1]$.
\end{lemma}
\begin{proof}
Only accumulation at $1$ needs attention. Choose a strictly increasing sequence of coincidences tending to $1$. Repeated application of Rolle's theorem gives a sequence of coincidences tending to $1$ for each derivative. Since $M^{(j)}$ is nondecreasing on $(0,1)$, monotone convergence gives
\[
 \sum_{n\ge j}\binom nj m_n=H^{(j)}(1)/j!\quad(j\ge0).
\]
For $r>0$ inside the Taylor radius of $H$ at $1$, summation of nonnegative terms now gives
\[
 \sum_n m_n(1+r)^n
 =\sum_{j\ge0}r^j\sum_{n\ge j}\binom nj m_n=H(1+r)<\infty .
\]
So $M$ extends analytically across $1$ and the identity theorem applies.
\end{proof}

Put $m=\pi K$ and let $M$ be its generating function. Integration of \eqref{zero} with respect to $\pi$ at any tested time gives
\[
 M(u(q))=\frac{m_0}{p_0}G(u(q)).
\]
The nodes are distinct. Lemma~\ref{positive} and normalization at $1$ show that $m=p$. By Jensen's inequality, $K$ therefore acts contractively from $L^2(p)$ to $L^2(\pi)$. In particular $\|K_n\|_2\le\sqrt{p_n}$. This estimate makes
\begin{equation}\label{analytic}
 V(q)=c(q)\sum_{n\ge0}u(q)^n K_n
\end{equation}
an $L^2(\pi)$-valued real analytic function near $[0,1]$. Indeed $\sum_n w^n\sqrt{p_n}<\infty$ for $0<w<\sqrt R$ by Cauchy--Schwarz and \eqref{exp}, giving local normal convergence upon complexification.

\begin{lemma}\label{spectral}
Let $A$ be a nonnegative self-adjoint operator on a Hilbert space, $f$ a vector and $V$ vector-valued real analytic near $[0,1]$. If $V(q)=q^A f$ at infinitely many distinct $q\in(0,1)$, then equality holds for every $0<q<1$.
\end{lemma}
\begin{proof}
Let $E$ denote the spectral resolution of $A$. If the sample set accumulates at any $b\in(0,1]$, project onto $E([0,M])$ for $M<\infty$. The projected right side is analytic in a neighborhood of every strictly positive $q$, including $1$, by boundedness of the restricted generator. Apply the identity theorem and let $M\to\infty$.

Otherwise take a sequence $q_i\downarrow0$ from the sample set. Fix an integer $k\ge0$ and $0<\delta<1/2$. With $D=E([k+\delta,k+1-\delta])$,
\begin{equation}\label{gap}
 q_i^{k+1-\delta}\|Df\|\ \le\ \|DV(q_i)\|\
 \le\ q_i^{k+\delta}\|Df\|.
\end{equation}
The upper bound forces every Taylor coefficient through order $k$ of $DV$ at zero to vanish. Otherwise dividing by the lowest nonzero power would give a nonzero limit in norm. Thus $DV(q)=O(q^{k+1})$ as $q\downarrow0$. The lower bound in \eqref{gap} forces $Df=0$. Letting $\delta\downarrow0$ for each $k$ leaves the spectral measure of $f$ supported on $\N$. The series
\[
 q^A f=\sum_{k\ge0}q^k E(\{k\})f
\]
is now analytic for $|q|<1$, including zero. The accumulating equalities imply the result. The identity theorem for vector-valued functions follows by pairing with arbitrary vectors.
\end{proof}

\begin{proof}[Proof of Theorem~\ref{main}, part 1]
The spectral theorem gives $P_t=\exp(-tA)$ for a nonnegative self-adjoint $A$. To see this directly, $P_t=P_{t/2}^2$ is positive as an operator, and $P_1$ is injective since $P_1f=0$ would imply $P_{2^{-j}}f=0$ for every $j$, hence $f=0$. Unique positive roots give $P_t=P_1^t$ at rational times and strong continuity gives the rest. Take $A=-\log P_1$ by spectral calculus.

Apply Lemma~\ref{spectral} to \eqref{analytic} with $f=K_0$. This gives $P_tK\pz=KQ_t\pz$ in $L^2(\pi)$ at all positive times. Thus for $s,t>0$,
\[
 (P_sK-KQ_s)Q_t\pz=P_{s+t}K\pz-KQ_{s+t}\pz=0 .
\]
For fixed $s$, take a countable dense set of $t$ and intersect the associated full-measure sets. By \eqref{col} the two probability rows at each remaining input have equal generating functions on a dense subset of $(0,1)$. Coefficient uniqueness gives $P_sK=KQ_s$ almost everywhere.
\end{proof}

\section{Recovering rows at exceptional inputs}\label{versions}

Two consequences of \eqref{col} will be used repeatedly. First, finite measures on $\N$ are separated by their integrals against $Q_t\pz$, $t>0$, since $u(\e^{-t})$ sweeps $(0,1)$. Second, for fixed $s>0$, right multiplication by $Q_s$ is injective. Indeed $\alpha Q_s=\beta Q_s$ gives agreement against $Q_{s+t}\pz$ for every $t>0$. The nodes in this case still contain an open interval.

\begin{lemma}\label{version}
Under \eqref{A}, if $P_tK=KQ_t$ almost everywhere for each $t>0$, there is a unique pointwise link $\widetilde K$ agreeing with $K$ almost everywhere.
\end{lemma}
\begin{proof}
Set $L_t=P_tK$. Absolute continuity removes the time-dependent exceptional sets when integrating against a positive-time transition. Hence at every $x$,
\begin{equation}\label{entrance}
 L_s(x,\cdot) Q_t=L_{s+t}(x,\cdot)\qquad(s,t>0).
\end{equation}
Fix $x$ and extract a coordinatewise convergent subsequence of $L_{1/j}(x,\cdot)$, with limit $v$ of mass at most one. For fixed $t>0$ use \eqref{entrance} with times $1/j$ and $t-1/j$ for large $j$. Applying it to $\pz$ and taking limits gives
\[
 L_t(x,0)=v Q_t\pz .
\]
Indeed the nodes tend to $u(\e^{-t})<1$, so a geometric majorant controls the sum. For $a>0$, \eqref{entrance} now gives $L_t(x,\cdot)Q_a\pz=vQ_tQ_a\pz$. Separation gives $L_t(x,\cdot)=vQ_t$, which also forces $v$ to have unit mass. Injectivity makes this limit unique. Consequently the whole sequence converges coordinatewise, and the limit defines a measurable row $\widetilde K(x,\cdot)$.

At time one, $\widetilde K Q_1=L_1=KQ_1$ almost everywhere, so $\widetilde K=K$ almost everywhere. By \eqref{A}, $P_t\widetilde K=L_t=\widetilde K Q_t$ everywhere. Every other link version has the same image under $Q_1$ at each input and therefore coincides with $\widetilde K$.
\end{proof}

\begin{proof}[Proof of Theorem~\ref{main}, parts 2--4]
The existence and uniqueness assertion follows from part 1 and Lemma~\ref{version}. Now let the tests hold pointwise and let $\widetilde K$ be as in Lemma~\ref{version}. At each $x$ the generating functions of $K(x,\cdot)$ and $\widetilde K(x,\cdot)$ agree at all tested nodes, since $P_tK_0=P_t\widetilde K_0$ everywhere. Their difference is bounded and analytic on the unit disk $\D$. Its zeros, if the difference is nonzero, must satisfy the Blaschke condition~\cite{blaschke}. For clarity, remove any zero at the origin by division by the corresponding power of $z$. Divide out finitely many distinct real zeros $a$ by factors $(a-z)/(1-az)$. The sup norm does not increase, by the maximum principle on circles with radii tending to one. Evaluating at zero bounds the products $\prod a$ below by a fixed positive constant. Since $1-a\le-\log a$, we obtain $\mathcal B(T)<\infty$. This proves part 2.

For part 3, accumulation of test times at a finite point in $[0,\infty)$ implies $\mathcal B(T)=\infty$. Otherwise choose $t_i\to\infty$ in $T$ and fix $x$ and a time $s$ as in \eqref{B}. Write $\alpha=L_s(x,\cdot)$, $\beta=K(x,\cdot)Q_s$. The row $\alpha$ satisfies
\[
 \alpha_n\le\left\|\frac{\dd P_s(x,\cdot)}{\dd\pi}\right\|_2
                 \sqrt{p_n}
\]
and hence has a generating function analytic near $[0,1]$. For $t_i>s$, \eqref{entrance} and the tests give $\alpha Q_{t_i-s}\pz=\beta Q_{t_i-s}\pz$. Lemma~\ref{positive} gives $\alpha=\beta$. Injectivity of $Q_s$ and $\alpha=\widetilde K(x,\cdot)Q_s$ finish the argument.

Finally, equality of all counts at $s$ implies equality at every positive integer multiple of $s$ by composition. Parts 1 and 2 give the link version. Since $KQ_s=P_sK=P_s\widetilde K=\widetilde KQ_s$ everywhere, injectivity gives part 4.
\end{proof}

\section{Sharpness of the time conditions}\label{sharp}

\subsection{A finite list of observations}
Suppose $\pi$ admits a measurable set of probability strictly between zero and one. There is then a function $h$ of mean zero with $0<|h(x)|\le1$ at every input, for example the indicator of that set minus its probability. This includes the two-state chain with uniform equilibrium and unit jump rates in both directions, which satisfies both \eqref{A} and \eqref{B}.

\begin{proposition}\label{finite}
For every finite $T\subset(0,\infty)$ there is a kernel $K$ with $\pi K=p$ and $K(x,n)\ge p_n/2$ whose zero-count test succeeds exactly at the times in $T$, at every input. More generally, any finite collection of comparisons of bounded count observables at prescribed positive times can hold everywhere for a kernel with no link version.
\end{proposition}
\begin{proof}
Write $a_t=u(\e^{-t})$. For the first assertion take the coefficients $v_n$ of the polynomial
\[
 V(z)=z(z-1)\prod_{t\in T}(z-a_t).
\]
Put $K(x,n)=p_n+\varepsilon h(x)v_n$ for $\varepsilon>0$ small enough that $\varepsilon|v_n|\le p_n/2$ for all $n$. The factor $z-1$ preserves row mass and centering $h$ preserves the marginal. Since $v_0=0$, the difference at zero is
\begin{equation}\label{res}
 (KQ_t-P_tK)(x,0)=\varepsilon h(x)c(\e^{-t})V(a_t).
\end{equation}
The only roots in $(0,1)$ are the prescribed nodes. This also covers $T=\varnothing$.

For $m$ prescribed pairs $(t_i,f_i)$ with $f_i$ bounded, choose a nonzero real vector $v$ supported on $\{1,\ldots,2m+2\}$ solving
\[
 \sum_n v_n=0,\qquad
 \sum_n v_nf_i(n)=\sum_n v_n(Q_{t_i}f_i)(n)=0
 \quad(1\le i\le m).
\]
There are at most $2m+1$ constraints. With the same construction both predictions for $f_i$ equal $pf_i$ at $t_i$. Formula~\eqref{res} still holds with $V(z)=\sum_n v_nz^n$ and gives failure almost everywhere at all but finitely many times. Invariance of $\pi$ implies that a modification on a null set cannot repair this failure almost everywhere at any such fixed time.
\end{proof}

\subsection{An infinite list with finite Blaschke sum}
The next counterexample places the ambiguity in the initial law at a single exceptional state. We first need two discrete probability laws with specified generating-function coincidences.

\begin{lemma}\label{blasch}
For $S\subset(0,1)$ with $\sum_{a\in S}(1-a)<\infty$ there are distinct probability laws $\alpha,\beta$ on $\N$ whose generating functions agree in $(0,1)$ exactly on $S$.
\end{lemma}
\begin{proof}
The set is at most countable. Define the Blaschke product and a modified function by
\[
 B(z)=\prod_{a\in S}\frac{a-z}{1-az},\qquad H(z)=(1-z)^2 B(z).
\]
The empty product is one. Each factor has modulus at most one on $\D$, and its difference from one has modulus $(1-a)|1+z|/|1-az|$. Thus the product converges locally uniformly, has precisely the stated zeros and satisfies $B(0)>0$. The factor $(1-z)^2$ ensures that the Taylor coefficients of $H$ are absolutely summable. Indeed for finite products $B_F$,
\[
 |(1-z)^2 B_F'(z)|
 \le\sum_{a\in F}(1-a^2)\frac{|1-z|^2}{|1-az|^2}
 \le4\sum_{a\in S}(1-a^2),
\]
since $|1-z|\le |1-az|+(1-a)|z|\le2|1-az|$. Passing to the limit shows $H'$ bounded on $\D$.

Write $H(z)=\sum d_n z^n$. The coefficients are real. Parseval's identity on circles applied to $H'$ and passage to radius one give $\sum_{n\ge1}n^2|d_n|^2<\infty$. Cauchy--Schwarz gives $\sum |d_n|<\infty$. The radial limit $H(1-)=0$ gives $\sum d_n=0$, while $d_0>0$. Dividing positive and negative parts by their common positive mass gives the required laws.
\end{proof}

\begin{theorem}\label{null}
Fix a $Q$ satisfying \eqref{exp}--\eqref{col} that is also reversible and strongly continuous on $L^2(p)$. The condition $\mathcal B(T)=\infty$ is necessary and sufficient for the pointwise zero-count tests on $T$ to imply pointwise intertwining for every input semigroup as in Theorem~\ref{main} satisfying \eqref{A}.
\end{theorem}
\begin{proof}
Only necessity remains. If $\mathcal B(T)<\infty$, take the laws of Lemma~\ref{blasch} for $S=\{a_t:t\in T\}$. Adjoin a state $\star$ to $\N$ and put $\pi(\star)=0$, $\pi(n)=p_n$. Take $P_0=I$. For $t>0$ put
\[
 \begin{array}{ll}
 P_t(n,\cdot)=Q_t(n,\cdot), & P_t(\star,\cdot)=\alpha Q_t,\\
 K(n,\cdot)=\delta_n,       & K(\star,\cdot)=\beta .
 \end{array}
\]
The transitions place no mass on $\star$. The semigroup law holds even at $\star$ since $(\alpha Q_s)Q_t=\alpha Q_{s+t}$. Condition \eqref{A} follows from $p_n>0$, and on $L^2(\pi)$ the input semigroup is just $Q$. The kernel has $\pi K=p$. At $\star$ the two predictions are $\alpha Q_t$ and $\beta Q_t$, so their zero probabilities coincide exactly on $T$. At ordinary states all comparisons hold. This construction uses strong continuity in $L^2(\pi)$ only. It imposes no continuity at time zero from the extra state.
\end{proof}

\section{Two count dynamics and a diffusion example}\label{examples}

\subsection{Linear birth and death with immigration}
Here are explicit models for which the condition in Theorem~\ref{null} reduces to
\begin{equation}\label{simple}
 \sum_{t\in T}\e^{-t}=\infty .
\end{equation}
Time is normalized to unit decay of the excess mean. As before, $q=\e^{-t}$. Write $z^\cdot$ for the function $n\mapsto z^n$, with $0^0=1$.

\paragraph{Poisson equilibrium.}
For immigration rate $\mu>0$ and death rate $n$ in state $n$, take
\[
 Q_t[z^\cdot](n)=\exp[-\mu(1-q)(1-z)](1-q+qz)^n.
\]
This is the transform of the sum of independent Poisson and binomial variables, with parameters $\mu(1-q)$ and $(n,q)$ respectively. The invariant generating function is $G(z)=\exp[-\mu(1-z)]$. Here $u(q)=1-q$.

\paragraph{Negative binomial equilibrium.}
Fix $\ell,\theta>0$. Take birth rate $\ell(n+\theta)$ and death rate $(1+\ell)n$ in state $n$. The associated transforms are
\begin{align}
 D_q(z)&=1+\ell(1-q)(1-z),&
 \psi_q(z)&=1-\frac{q(1-z)}{D_q(z)},\label{functions}\\
 Q_t[z^\cdot](n)&=D_q(z)^{-\theta}\psi_q(z)^n,&
 G(z)&=[1+\ell(1-z)]^{-\theta}.\label{nb}
\end{align}
These formulas also define the semigroup directly. Indeed $D_q^{-\theta}$ is a probability generating function by the binomial series, and with $d=\ell(1-q)$,
\[
 \psi_q(z)=1-\frac q{1+d}+\frac{qz}{(1+d)D_q(z)} .
\]
Substitution gives $D_q(z)D_r(\psi_q(z))=D_{qr}(z)$ and $\psi_r(\psi_q(z))=\psi_{qr}(z)$, and differentiation at time zero gives the displayed rates. Here
\[
 1-u(q)=\frac{q}{1+\ell(1-q)}\in[q/(1+\ell),q].
\]
This proves the equivalence with \eqref{simple} in both models.

For completeness, stationarity and reversibility follow from the symmetric joint generating functions $\sum_n p_n w^n Q_t[z^\cdot](n)$. With $a=1-w$ and $b=1-z$ these are, respectively,
\[
 \exp[-\mu(a+b-qab)],\qquad
 [1+\ell(a+b)+\ell\{\ell(1-q)-q\}ab]^{-\theta}.
\]
Taking $w=1$ gives $G(z)$. The Poisson semigroup law follows by substitution, as in \eqref{functions}. In both models $Q_t(n,\cdot)$ tends to $\delta_n$ as $t\downarrow0$ by the transforms. Dominated convergence on finitely supported functions and contractivity give strong continuity on $L^2(p)$. Both invariant laws have full support and an exponential moment. Thus Theorem~\ref{null} applies.

\subsection{A diffusion with no exceptional-state obstruction}\label{lag}
Use $\theta=1$ in \eqref{nb}, so $p_n=\ell^n/(1+\ell)^{n+1}$. The continuous counterpart is the shape-one Laguerre process on $[0,\infty)$ with equilibrium $\pi(\dd x)=\e^{-x}\dd x$ and transitions
\begin{equation}\label{diffusion}
 P_t[\e^{-b\,\cdot}](x)=
 \frac{1}{1+(1-q)b}\exp\!\left(-\frac{qxb}{1+(1-q)b}\right),\qquad b\ge0.
\end{equation}
One link is the Poisson kernel with mean $\ell x$~\cite{gateway}. Substitution of $b=\ell(1-z)$ into \eqref{diffusion} gives the same transform as averaging \eqref{nb} over that Poisson law.

The semigroup law follows by substitution in \eqref{diffusion}. To check regularity, take $J$ Poisson with mean $qx/(1-q)$ and then a gamma variable of shape $J+1$ and scale $1-q$. Its transform is \eqref{diffusion}. Its density relative to $\pi$ is
\begin{equation}\label{density}
 \frac{\e^{-q(x+y)/(1-q)}}{1-q}
 \sum_{j\ge0}\frac{1}{(j!)^2}\left(\frac{qxy}{(1-q)^2}\right)^j
 \ \le\ \frac{\e^x}{1-q}.
\end{equation}
For the bound, use $\sum v^j/(j!)^2\le \exp(2\sqrt v)$ and $2\sqrt{qxy}\le x+qy$. Symmetry gives stationarity and reversibility. Convergence of the Laplace transforms to those of $\delta_x$ as $t\downarrow0$ gives pointwise convergence on bounded continuous functions, hence strong continuity by density and contraction. Formula~\eqref{density} verifies both \eqref{A} and \eqref{B}.

\begin{corollary}\label{application}
For \eqref{nb} with $\theta=1$ and input \eqref{diffusion}, the pointwise zero-count tests force every passing kernel to be a link if and only if the set of test times is infinite. This is unchanged if $\pi K=p$ is required in advance. Infinite tests almost everywhere determine a unique pointwise link version. One full count comparison at any one positive time suffices pointwise.
\end{corollary}
\begin{proof}
Apply Theorem~\ref{main} and Proposition~\ref{finite}. In the finite construction one may also use the continuous function $h(x)=\e^{-x}-1/2$, which has mean zero and vanishes at just one point. Then a failed test fails almost everywhere.
\end{proof}

\paragraph{Why a version is needed.}
Set $K(x,\cdot)=p$ for $x>0$ and $K(0,\cdot)=\delta_0$. Its marginal is still $p$ and, by \eqref{density}, $P_tK(x,\cdot)=p$ for every input and every $t>0$. All tests pass simultaneously on $(0,\infty)$. At the origin, however,
\[
  (KQ_t)(0,0)=\frac{1}{1+\ell(1-q)}>\frac{1}{1+\ell}=(P_tK)(0,0).
\]
Thus even measuring every positive time off one null set leaves the value at that input undetermined. Lemma~\ref{version} selects the constant kernel with row $p$.

\newpage
\subsection{Two exact discrepancies}\label{numbers}
Take $\ell=1$, $h(x)=\e^{-x}-1/2$ and $K(x,n)=2^{-n-1}+\varepsilon h(x)v_n$ with $V(z)=\sum v_nz^n$. In the following two examples $V(1)=0$ and $\varepsilon |v_n|\le2^{-n-1}$, so all rows are positive and the marginal is unchanged.

\paragraph{One successful time.}
Take $V(z)=z(z-1)(z-2/3)$ and $\varepsilon=1/16$. At $q=1/2$ the test passes everywhere, since $u(1/2)=2/3$. At $q=2/3$ and $x=0$, $u(q)=1/2$ and \eqref{res} gives
\[
 (KQ_t-P_tK)(0,0)=\frac1{16}\,\frac12\,\frac34\,\frac1{24}=\frac1{1024}.
\]

\paragraph{Two counts at the same time.}
Keep $q=1/2$ and take $\varepsilon=1/1024$ and
\[
 V(z)=z^2(z-1)(3z-2)^2=-4z^2+16z^3-21z^4+9z^5 .
\]
The generating function of $P_tK-KQ_t$ at input $x$ is
\[
 \varepsilon\left[(P_t h)(x)V(z)-h(x)\frac{V(\psi_q(z))}{D_q(z)}\right],
 \qquad \frac{V(\psi_q(z))}{D_q(z)}=\frac{32z^2(z-1)}{(3-z)^6}.
\]
Both coefficients of orders zero and one vanish at every input. At $x=0$, \eqref{diffusion} gives $(P_t h)(0)=1/6$. Count two detects the failure at the very same time,
\[
 (P_tK-KQ_t)(0,2)=\frac1{1024}\left(-\frac46+\frac{16}{729}\right)
 =-\frac{235}{373248}.
\]
The first construction conceals an error at a different time. The second conceals an error at the tested time by placing it beyond the observed counts. Both concern exact probabilities.

\section*{Scope of formal checks and use of AI}
Lean~4 formalizations cover the determination statements in Corollary~\ref{application} for the shape-one pair, by a different proof, and rational calculations from Section~\ref{numbers}. The general semigroup arguments, the Blaschke threshold and the extension to arbitrary finite collections of observables are written proofs. The ancillary files check only the examples. Generative AI assisted with mathematical development, formalization, checking and preparation of the text.

\end{document}